\documentclass[11pt]{article}
\usepackage[a4paper,margin=28mm]{geometry}
 \usepackage{amsmath,amssymb,amsthm,mathtools}
  \usepackage{graphicx}
\usepackage{microtype}
\usepackage[colorlinks=true,linkcolor=blue,citecolor=blue,urlcolor=blue]{hyperref}

 \def\draw #1 by #2 (#3){
  \vbox to #2{
    \hrule width #1 height 0pt depth 0pt
    \vfill
    \special{picture #3} 
    }
  }

 \def\scaleddraw #1 by #2 (#3 scaled #4){{
  \dimen0=#1 \dimen1=#2
  \divide\dimen0 by 1000 \multiply\dimen0 by #4
  \divide\dimen1 by 1000 \multiply\dimen1 by #4
  \draw \dimen0 by \dimen1 (#3 scaled #4)}
  }
\newcommand{\one}{\mathbf{1}}
\newcommand{\RR}{\mathbb{R}}
\newcommand{\cL}{\mathcal{L}}

\DeclareMathOperator{\vol}{vol}
\DeclareMathOperator{\diam}{diam}
\DeclareMathOperator{\dist}{dist}
\DeclareMathOperator{\diag}{diag}

\newtheorem{theorem}{Theorem}[section]
\newtheorem{conjecture}{Conjecture}
\newtheorem{example}{Example}
\newtheorem{problem}[example]{Problem}
\newtheorem{defin}[theorem]{Definition}
\newtheorem{lemma}[theorem]{Lemma}
\newtheorem{corollary}[theorem]{Corollary}

\newtheorem{remark}[theorem]{Remark}
\newtheorem{nt}{Note}

 \newtheorem{rule-def}[theorem]{Rule}

\begin{document}
\baselineskip 16pt
 \newcommand{\la}{\lambda}
 \newcommand{\si}{\sigma}
 \newcommand{\ol}{1-\lambda}
 \newcommand{\be}{\begin{equation}}
 \newcommand{\ee}{\end{equation}}
 \newcommand{\bea}{\begin{eqnarray}}
 \newcommand{\eea}{\end{eqnarray}}

 \begin{center}
 {\Large \bf Nordhaus–Gaddum--type problems for the normalized algebraic connectivity: optimal bounds and extremal graphs}\\

  \vspace{10mm}

 {\large \bf Shaowei Sun$^{a}$, Ziao Zhang$^{a}$, Kinkar Chandra Das$^{b,}$\footnote{Corresponding author} }

 \vspace{9mm}

 \baselineskip=0.20in
$^a${\it School of Science, Zhejiang University of Science and Technology,\\
 Hangzhou, Zhejiang, 310023, PR China \/}\\[2mm]
  $^c${\it Department of Mathematics, Sungkyunkwan University, Suwon 16419, Republic of Korea\/}\\[2mm]

  {\rm E-mail:} {\tt sunshaowei2009@126.com,\,3472104738@qq.com,\,kinkardas2003@gmail.com}
 \vspace{4mm}

 \end{center}

 \baselineskip=0.23in

 \begin{abstract}
The Nordhaus--Gaddum--type problem concerns how a given graph parameter behaves for a graph $G$ and its complement $\overline{G}$. In this paper, we study this problem for the normalized algebraic connectivity $\lambda_2(G)$, the second smallest eigenvalue of the normalized Laplacian matrix. We first determine the minimum of $\max\{\lambda_2(G),\lambda_2(\overline{G})\}$ over all $n$-vertex graphs for $n\ge 488$, and characterize all extremal graphs. This improves the lower bound of Kim and Madras {\bf [A Nordhaus–Gaddum problem for the spectral Gap of a graph J. Graph Theory 110 (2) (2025) 132--144]} and confirms a conjecture of Faught, Kempton and Knudson {\bf [A Nordhaus–Gaddum type problem for the normalized Laplacian spectrum and graph Cheeger constant, Appl. Math. Comput. 480 (2024) 128920]} for $n\ge488$. As a direct consequence, the same lower bound holds for $\lambda_2(G)+\lambda_2(\overline{G})$, with the same equality cases.

When both $G$ and $\overline{G}$ are connected, stronger lower bounds on 
$\max\{\lambda_2(G),\lambda_2(\overline{G})\}$ and  $\lambda_2(G)+\lambda_2(\overline{G})$ are obtained.
 In particular, we show that these bounds are asymptotically optimal by constructing a class of graphs that attains these leading terms. This answers a question of Kim and Madras on the optimal exponent and determines the sharp leading constants for both quantities.
 \vspace{5mm}


 \end{abstract}

 \vspace*{3mm}

 \baselineskip=0.30in

\section{Introduction}

The Nordhaus--Gaddum--type problems originate from the work of Nordhaus
and Gaddum~\cite{NG}, who obtained sharp bounds for the sum
and product of the chromatic numbers of a graph and its
complement. Since then, analogous questions have been studied
for many graph parameters, including eigenvalues of various graph matrices; see the comprehensive survey~\cite{AH}.
For spectral parameters measuring connectivity, a basic
question is how small such a parameter can be simultaneously
for a graph $G$ and its complement $\overline{G}$.

The most classical such parameter is the algebraic connectivity $\mu_2(G)$, i.e., the second smallest eigenvalue of the Laplacian matrix of $G$.
The Laplacian spread conjecture, a well-known Nordhaus--Gaddum conjecture for $\mu_2(G)$,  asserts that $\mu_2(G)+\mu_2(\overline G)\ge1$ with equality holding if and only if $G$ or $\overline{G}$ is isomorphic to the join of an isolated vertex and a disconnected graph of order $n-1$. It was first proposed in \cite{YL,ZSH} in 2011 and had been established for several classes of graphs. In 2021, Einollahzadeh and Karkhaneei~\cite{EK} confirmed this conjecture; they also obtained  $\max\{\mu_2(G),\mu_2(\overline G)\}\ge1-O(n^{-\frac13})$ for every graph of order $n$.

These results show that the Nordhaus--Gaddum--type problem for the algebraic connectivity is well understood, at least at the level of the optimal constants and their extremal characterization.  This naturally raises the question of whether analogous phenomena persist for spectral parameters that are more sensitive to the local structure of the graph. A natural candidate is the normalized algebraic connectivity $\lambda_2(G)$, defined as the second smallest eigenvalue of the normalized Laplacian matrix of $G$. It is positive precisely when $G$ is connected, and, through Cheeger inequalities and its interpretation as a random walk spectral gap, this parameter is closely
related to graph expansion and the behavior of random
walks; see \cite{Chung}.

However, the methods developed for the Laplacian matrix do not carry over directly. Unlike the Laplacian spectrum, the normalized Laplacian spectrum does not admit a simple relation  between a graph and its complement. Consequently, the approach used to obtain Nordhaus--Gaddum--type bounds on $\mu_2(G)$ is not directly applicable to the corresponding problem for $\lambda_2(G)$,  and a separate analysis is required. This is precisely the direction initiated by Faught, Kempton and Knudson~\cite{FKK}, who studied Nordhaus--Gaddum--type problems for $\lambda_2(G)$ through the isoperimetric number and the Cheeger constant. They proved that $\max\{\lambda_2(G),\lambda_2(\overline{G})\}>\frac{2}{n^2}$ for every graph of order
$n\ge2$ and proposed the following two conjectures.

\begin{conjecture}[\cite{FKK}]\label{conj:max}
Let $G$ be a graph of order $n\ge5$. Then
\[
\max\{\lambda_2(G),\lambda_2(\overline{G})\}\ge\frac2{n-1}.
\]
\end{conjecture}

\begin{conjecture}[\cite{FKK}]\label{conj:sum}
If $G$ and $\overline G$ are connected graphs of order $n$,
then
\[
\lambda_2(G)+\lambda_2(\overline{G})\ge\frac2{\sqrt n}.
\]
\end{conjecture}

Later, Kim and Madras~\cite{KM} used couplings of Markov chains
to improve the lower bound on $\max\{\lambda_2(G),\lambda_2(\overline{G})\}$ to 
$\frac{3-\sqrt5}{8(n-1)}$. Recently, Liu together with the first and third authors~\cite{LSD} improved this bound to $\frac{1}{n-1}$.
A gap remains between this bound and the conjectured bound in Conjecture~\ref{conj:max}.
They also constructed an infinite family of connected
graphs with connected complements satisfying
$\lambda_2(G)+\lambda_2(\overline{G})\le16n^{-\frac34}$,
which disproves Conjecture~\ref{conj:sum}.
This construction leaves open the
optimal decay rate in the connected case.
More precisely, they asked for the smallest exponent $p$
for which there exists a constant $c_p>0$ such that
$\lambda_2(G)+\lambda_2(\overline{G})\ge c_pn^{-p}$
whenever $G$ and $\overline G$ are connected. 
Their results place this exponent in the interval
$[\frac34,1]$.
Thus it is also natural to determine the optimal $p$ and the corresponding leading constant.

In this paper, we first confirm Conjecture~\ref{conj:max} for $n\ge 488$
and characterize all extremal graphs.
\begin{theorem}\label{thm:main}
Let $G$ be a graph of order $n\ge488$. Then
\[
\max\{\lambda_2(G),\lambda_2(\overline{G})\}\ge\frac2{n-1}
\]
with equality if and only if
$G\cong K_1\vee(2K_s)$ or $G\cong K_1\cup K_{s,s}$, where $n=2s+1$.
\end{theorem}

since one of $G$ and $\overline{G}$ is disconnected in the extremal graphs, the above theorem directly implies the following lower bound on $\lambda_2(G)+\lambda_2(\overline{G})$ with the same equality cases, which is obtained in \cite{LSD}.
\begin{corollary}[\cite{LSD}]\label{cc1}
Let $G$ be a graph of order $n\ge488$. Then
\[
\lambda_2(G)+\lambda_2(\overline{G})\ge\frac2{n-1}
\]
with equality if and only if
$G\cong K_1\vee(2K_s)$ or $G\cong K_1\cup K_{s,s}$, where $n=2s+1$.
\end{corollary}

Theorem~\ref{thm:main} shows that the lower bound 
$\frac{2}{n-1}$ is optimal, but its equality cases have one of $G$ and $\overline{G}$ disconnected. We therefore consider the optimal lower bound when both graphs are connected. 
For $n\ge4$, let
$$ F_n=\min_{\substack{|V(G)|=n\\G,\,\overline G\text{ connected}}}
\max\{\lambda_2(G),\lambda_2(\overline{G})\}~~\mbox{and}~~
S_n=\min_{\substack{|V(G)|=n\\G,\,\overline G\text{ connected}}}
\bigl(\lambda_2(G)+\lambda_2(\overline{G})\bigr).$$
We obtain stronger bounds on $F_n$ and $S_n$ in the connected case.
\begin{theorem}\label{thm:explicit}
For $n\ge10^{48}$, we have
\[
F_n\ge\frac{54^{1/4}}{n^{3/4}+58n^{17/24}} ~~~\mbox{and  }~~
S_n\ge\frac{2^{9/4}}{n^{3/4}+58n^{17/24}}.
\]
\end{theorem}

Moreover, we show that the leading terms in both bounds are optimal by constructing a class of graphs.
\begin{theorem}\label{thm:asymptotic} 
$\lim_{n\to\infty}n^{\frac34}F_n=54^{\frac14}$ and 
$\lim_{n\to\infty}n^{\frac34}S_n=2^{\frac94}$.
\end{theorem}

Theorem~\ref{thm:asymptotic} answers the question of
Kim and Madras concerning the optimal exponent and
determines the sharp leading constants for both quantities.
Although $F_n\le S_n\le2F_n$, these comparisons alone
do not determine either leading constant from the other.

The rest of the paper is organized as follows.
Section~\ref{sec:preliminaries} gives the notation and preliminary results.
Section~\ref{sec:finite} gives the  proof of Theorem~\ref{thm:main}.
Section~\ref{sec:product} proves Theorems~\ref{thm:explicit} and \ref{thm:asymptotic}. The last section concludes the paper and proposes some open problems.

\section{Preliminaries}\label{sec:preliminaries}
Throughout this paper, all graphs are finite, simple and undirected.
Let $G$ be a graph of order $n$, with vertex set
$V(G)=\{1,\ldots,n\}$ and edge set $E(G)$.
Its complement is denoted by $\overline G$.
We write $i\sim j$ if $ij\in E(G)$. The degree of a vertex $i$ is denoted by $d_G(i)$ and
$\vol(G)=\sum_{i\in V(G)}d_G(i)=2|E(G)|$.
Let $A(G)$ and $D(G)=\diag(d_G(1),\ldots,d_G(n))$
be the adjacency and degree matrices of $G$, respectively.
Then  The Laplacian and normalized Laplacian matrices of $G$ are
defined by
\[
L(G)=D(G)-A(G) ~~\mbox{and}~~
\cL(G)=D(G)^{-1/2}L(G)D(G)^{-1/2},
\]
where the diagonal entry of $D(G)^{-1/2}$ corresponding to
an isolated vertex is declared to be zero.
The eigenvalues of $\cL(G)$ are ordered as
$0=\lambda_1(G)\le\lambda_2(G)\le\cdots\le\lambda_n(G)$. For $n\ge2$, the eigenvalue $\lambda_2(G)$ is called the
normalized algebraic connectivity of $G$.
When only one graph is under consideration, we write
$\lambda_2=\lambda_2(G)$ and 
$\overline{\lambda_2}=\lambda_2(\overline G)$.

For vertices $i,j\in V(G)$, let
$\dist_G(i,j)$ be the length of a shortest path from $i$ to $j$. For a nonempty set $S\subseteq V(G)$, let
$\dist_G(i,S)=\min_{j\in S}\dist_G(i,j)$.
The diameter of $G$ is
$\diam(G)=\max_{i,j\in V(G)}\dist_G(i,j)$. For $S\subseteq V(G)$, the induced subgraph $G[S]$ is the graph whose vertex set is $S$ and whose edge set consists of all edges in $E(G)$ that have both endpoints in $S$.
For vertex-disjoint graphs $G_1,G_2$, their disjoint union is denoted by $G_1\bigcup G_2$, and their join $G_1\bigvee G_2$
is obtained from this union by adding all edges between
$V(G_1)$ and $V(G_2)$.
As usual, let $P_n$, $K_n$ and $K_{p\,q}$ ($p+q=n$) denote the path graph, the complete graph and the complete bipartite graph on $n$ vertices, respectively. 

For $\mathbf x=(x_1,\ldots,x_n)^T\in\RR^n$, the $p$-norm of $\mathbf{x}$ is defined as 
\[
\|\mathbf x\|_p
=\left(\sum_{i=1}^n|x_i|^p\right)^{1/p}
\quad(1\le p<\infty)~~\mbox{and}~~
\|\mathbf x\|_\infty=\max_i|x_i|.
\]
Write $x_{\max}=\max_i x_i$ and $x_{\min}=\min_i x_i$.
Define $(\mathbf x)_+
=\bigl((x_i)_+\bigr)_{i=1}^n$, where $(x_i)_+=\max\{x_i,\,0\}$. 
If $\mathbf x$ is indexed by $V(G)$, its subvector on $S$ is denoted by $\mathbf x_S=(x_i)_{i\in S}$.
For $\mathbf z\in\RR^{|S|}$, its zero extension
$\widetilde{\mathbf z}\in\RR^{|V(G)|}$ is defined by
\[
\widetilde z_i=
\begin{cases}
z_i,&i\in S,\\
0,&i\notin S.
\end{cases}
\]
The vector $\mathbf e_i$ denotes the vector
whose $i$-th component is $1$ and all other components are $0$. Vector and matrix inequalities are understood in the entrywise sense.

For a vertex subset $S\subseteq V(G)$, let $L_{G,S}$  denote the principal submatrix  of $L(G)$ indexed by $S$, i.e., the submatrix obtained by deleting the rows and columns indexed by $V(G)\setminus S$. Let $ \mathbf d_{S}=(d_G(i))_{i\in S}$. 
 Note that  $L_{G,S}\ne L(G[S])$ in general. If only one graph is under consideration, we write $L_S=L_{G,S}$.

For a graph $G$ and a vector $\mathbf{f}\in\RR^n$, define its energy by
\[
E_G(\mathbf{f})=\mathbf{f}^TL(G)\mathbf{f}
=\sum_{ij\in E(G)}(f_i-f_j)^2.
\]
If $G$ has at least one edge and $n\ge2$, define its degree-weighted mean
and weighted variance by
\[
c_{\mathbf{f}}=\frac{\sum_i d_G(i)f_i}{\vol(G)} ~~\mbox{and}~~
Q_G(\mathbf{f})
=\sum_i d_G(i)(f_i-c_{\mathbf{f}})^2
=\mathbf{f}^TD(G)\mathbf{f}-\vol(G)c_{\mathbf{f}}^2.
\]

Next, we present some tools that will be used in the proofs of the main theorems.
\begin{lemma}[\cite{CAV}]\label{lms1}
Let $G\cong K_1\vee(2K_s)$, where $s\ge1$ and $n=2s+1$.
Then $\lambda_2(G)=\frac{2}{n-1}$.
\end{lemma}

\begin{lemma}\label{lem:variational}
Let $G$ be a connected graph of order $n\ge2$. Then
\[
\lambda_2
=\min_{\mathbf{f}\notin\operatorname{span}\{\one\}}
\frac{E_G(\mathbf{f})}{Q_G(\mathbf{f})}.
\]
\end{lemma}
\begin{proof}
Since $G$ is connected, the eigenvalue $0$ of $\cL(G)$ is simple,
with eigenvector $D(G)^{1/2}\one$. Hence the Rayleigh principle gives
\[
\lambda_2
=\min_{\substack{\mathbf{u}\ne0\\
\mathbf{u}^TD(G)^{1/2}\one=0}}
\frac{\mathbf{u}^T\cL(G)\mathbf{u}}{\mathbf{u}^T\mathbf{u}}.
\]
Set $\mathbf{u}=D(G)^{1/2}\mathbf{h}$. Since $D(G)$ is invertible,
$\mathbf{u}\ne0$ if and only if $\mathbf{h}\ne0$. Also,
\[
\mathbf{u}^TD(G)^{1/2}\one=0
\quad\Longleftrightarrow\quad
\sum_i d_G(i)h_i=0
\quad\Longleftrightarrow\quad c_{\mathbf{h}}=0.
\]
Substituting $\mathbf{u}$ into the quotient gives
\[
\lambda_2
=\min_{\substack{\mathbf{h}\ne0\\c_{\mathbf{h}}=0}}
\frac{\mathbf{h}^TL(G)\mathbf{h}}{\mathbf{h}^TD(G)\mathbf{h}}
=\min_{\substack{\mathbf{h}\ne0\\c_{\mathbf{h}}=0}}
\frac{E_G(\mathbf{h})}{\mathbf{h}^TD(G)\mathbf{h}}.
\]
For every nonconstant $\mathbf{f}$, set
$\mathbf{h}=\mathbf{f}-c_{\mathbf{f}}\one$. Then
$\mathbf{h}\ne0$, $c_{\mathbf{h}}=0$, and
\[
E_G(\mathbf{h})=E_G(\mathbf{f}),\qquad
\mathbf{h}^TD(G)\mathbf{h}=Q_G(\mathbf{f}).
\]
Conversely, every nonzero $\mathbf{h}$ with $c_{\mathbf{h}}=0$
arises in this way by taking $\mathbf{f}=\mathbf{h}$.
Combining the above results, we obtain that 
\[
\lambda_2
=\min_{\mathbf{f}\notin\operatorname{span}\{\one\}}
\frac{E_G(\mathbf{f}-c_{\mathbf{f}}\one)}{(\mathbf{f}-c_{\mathbf{f}}\one)^TD(G)(\mathbf{f}-c_{\mathbf{f}}\one)}
=\min_{\mathbf{f}\notin\operatorname{span}\{\one\}}
\frac{E_G(\mathbf{f})}{Q_G(\mathbf{f})},
\]
which completes the proof.
\end{proof}

Let $\mathbf{f}$ be a minimizing vector in
Lemma~\ref{lem:variational}, and set
\[
\mathbf{x}
=\frac{\mathbf{f}-\frac1n(\one^T\mathbf{f})\one}
{f_{\max}-f_{\min}}.
\]
Then
$E_G(\mathbf{x})=(f_{\max}-f_{\min})^{-2}E_G(\mathbf{f})$ and
$Q_G(\mathbf{x})=(f_{\max}-f_{\min})^{-2}Q_G(\mathbf{f})$.
Thus $\mathbf{x}$ is also a minimizing vector, with
$\one^T\mathbf{x}=0$ and $x_{\max}-x_{\min}=1$.
A vector $\mathbf{x}$ satisfying
\[
\frac{E_G(\mathbf{x})}{Q_G(\mathbf{x})}=\lambda_2,
\qquad \one^T\mathbf{x}=0,\qquad x_{\max}-x_{\min}=1
\]
is called a \emph{range-normalized eigenfunction} of $G$.
For such a vector, we have
\[
x_{\min}<0<x_{\max},\qquad
x_{\min}<c_{\mathbf{x}}<x_{\max}.
\]
In particular, $|x_i|\le1$ and $|x_i-c_{\mathbf{x}}|\le1$ for every $i$.

\begin{lemma}\label{lem:normalization}
Let $G$ be a connected graph of order $n\ge2$, and let
$\mathbf{x}$ be a range-normalized eigenfunction of $G$. Then
\[
L(G)\mathbf{x}=\lambda_2D(G)(\mathbf{x}-c_{\mathbf{x}}\one).
\]
\end{lemma}
\begin{proof}
Set $\mathbf{u}=D(G)^{1/2}(\mathbf{x}-c_{\mathbf{x}}\one)$.
Since $\mathbf{x}$ is nonconstant, we have $\mathbf{u}\ne0$. Also,
\[
\mathbf{u}^TD(G)^{1/2}\one
=\sum_i d_G(i)(x_i-c_{\mathbf{x}})=0.
\]
By the definition of $\mathbf{x}$ and $L(G)\one=0$, we obtain
\begin{align*}
\frac{\mathbf{u}^T\cL(G)\mathbf{u}}{\mathbf{u}^T\mathbf{u}}
=\frac{(\mathbf{x}-c_{\mathbf{x}}\one)^TL(G)
(\mathbf{x}-c_{\mathbf{x}}\one)}
{(\mathbf{x}-c_{\mathbf{x}}\one)^TD(G)
(\mathbf{x}-c_{\mathbf{x}}\one)}=\frac{E_G(\mathbf{x})}{Q_G(\mathbf{x})}=\lambda_2.
\end{align*}
Thus $\mathbf{u}$ is a minimizing vector for the Rayleigh quotient
in the proof of Lemma~\ref{lem:variational}. Hence
$\cL(G)\mathbf{u}=\lambda_2\mathbf{u}$.
Substituting $\mathbf{u}$ and multiplying by $D(G)^{1/2}$ gives
\[
L(G)(\mathbf{x}-c_{\mathbf{x}}\one)
=\lambda_2D(G)(\mathbf{x}-c_{\mathbf{x}}\one).
\]
Since $L(G)\one=0$, we have
$L(G)\mathbf{x}=\lambda_2D(G)(\mathbf{x}-c_{\mathbf{x}}\one)$,
which completes the proof.
\end{proof}

\section{Proof of Theorem~\ref{thm:main}}\label{sec:finite}

\begin{lemma}\label{lem:coupling}
Let $\mathbf{z},\mathbf{y}\in\RR^n$ satisfy
$\one^T\mathbf{z}=\one^T\mathbf{y}=0$ and
$z_{\max}-z_{\min}=y_{\max}-y_{\min}=1$. Then
\[
\|\mathbf{z}\|_2^2\|\mathbf{y}\|_2^2
\le E_G(\mathbf{z})+E_{\overline G}(\mathbf{y}).
\]
\end{lemma}
\begin{proof}
Since the summand is symmetric in $i,j$ and zero when $i=j$, we have
\begin{align*}
\sum_{i<j}(z_i-z_j)^2(y_i-y_j)^2
&=\frac12\sum_{i,j}(z_i-z_j)^2(y_i-y_j)^2\\
&=\sum_{i,j}\bigl(z_i^2y_i^2+z_i^2y_j^2+2z_iz_jy_iy_j\\
&\hspace{24mm}-2z_i^2y_iy_j-2z_iz_jy_i^2\bigr).
\end{align*}
Factoring the sums and using $\one^T\mathbf{z}=\one^T\mathbf{y}=0$,
we obtain
\begin{align*}
\sum_{i<j}(z_i-z_j)^2(y_i-y_j)^2
&=n\sum_i z_i^2y_i^2
+\left(\sum_i z_i^2\right)\left(\sum_j y_j^2\right)
+2\left(\sum_i z_iy_i\right)^2\\
&\quad-2\left(\sum_i z_i^2y_i\right)\left(\sum_j y_j\right)
-2\left(\sum_i z_iy_i^2\right)\left(\sum_j z_j\right)\\
&=n\sum_i z_i^2y_i^2
+\|\mathbf{z}\|_2^2\|\mathbf{y}\|_2^2+2(\mathbf{z}^T\mathbf{y})^2.
\end{align*}
On the other hand, the range conditions give
$|z_i-z_j|\le1$ and $|y_i-y_j|\le1$. Thus
\begin{align*}
\sum_{i<j}(z_i-z_j)^2(y_i-y_j)^2
\le\sum_{ij\in E(G)}(z_i-z_j)^2
+\sum_{ij\in E(\overline G)}(y_i-y_j)^2=E_G(\mathbf{z})+E_{\overline G}(\mathbf{y}).
\end{align*}
Combining the above results proves the lemma.
\end{proof}

\begin{lemma}\label{lem:variance}
Let $G$ be a connected graph, and let $\mathbf{x}$ be a
range-normalized eigenfunction of $G$. If $\lambda_2<1$, then
\[
Q_G(\mathbf{x})\le
\frac{n-2}{2(1-\lambda_2)}\|\mathbf{x}\|_2^2.
\]
\end{lemma}
\begin{proof}
Since $\one^T\mathbf{x}=0$, we have
\[
\sum_{x_i>0}x_i=-\sum_{x_i<0}x_i=\frac12\|\mathbf{x}\|_1.
\]
Discarding products of opposite signs and including all pairs of
the same sign, we obtain
\begin{align*}
\sum_{ij\in E(G)}x_ix_j
&\le\sum_{\substack{i<j\\x_i,x_j>0}}x_ix_j
+\sum_{\substack{i<j\\x_i,x_j<0}}x_ix_j\\
&=\frac12\left[
\left(\sum_{x_i>0}x_i\right)^2+
\left(\sum_{x_i<0}x_i\right)^2-\sum_i x_i^2\right]\\
&=\frac14\|\mathbf{x}\|_1^2-\frac12\|\mathbf{x}\|_2^2.
\end{align*}
By the definition of $E_G$ and the Cauchy--Schwarz inequality,
\begin{align*}
\mathbf{x}^TD(G)\mathbf{x}
&=E_G(\mathbf{x})+2\sum_{ij\in E(G)}x_ix_j\le E_G(\mathbf{x})+\frac12\|\mathbf{x}\|_1^2-\|\mathbf{x}\|_2^2\le E_G(\mathbf{x})+\frac{n-2}{2}\|\mathbf{x}\|_2^2.
\end{align*}
Since $Q_G(\mathbf{x})\le\mathbf{x}^TD(G)\mathbf{x}$ and
$E_G(\mathbf{x})=\lambda_2Q_G(\mathbf{x})$, it follows that
\[
(1-\lambda_2)Q_G(\mathbf{x})
\le\frac{n-2}{2}\|\mathbf{x}\|_2^2,
\]
which completes the proof.
\end{proof}

\begin{lemma}\label{lem:inverse}
Let $G$ be connected and $\varnothing\ne S\subsetneq V(G)$.
Then $L_S$ is invertible and
$0\le(L_S^{-1})_{ij}\le R$ for any $i,j\in S$,
where $R=\max_{i\in S}\dist_G(i,V(G)\setminus S)$.
\end{lemma}
\begin{proof}
For any nonzero vector $\mathbf{z}\in\RR^S$, let $\widetilde{\mathbf{z}}$ be its zero
extension to $V(G)$. By the definition of $L_S$, we have
\[
\mathbf{z}^TL_S\mathbf{z}
=\sum_{\substack{ij\in E(G)\\i,j\in S}}(z_i-z_j)^2
+\sum_{\substack{ij\in E(G)\\i\in S,\,j\notin S}}z_i^2
=E_G(\widetilde{\mathbf{z}}).
\]
Note that $\widetilde{\mathbf{z}}\neq \mathbf{0}$ and it contains at least a zero entry as $S\subsetneq V(G)$. Combining these results with the condition that $G$ is connected, then there exists an edge $ij\in E(G)$ such that $\widetilde{z_i}-\widetilde{z_j}\neq 0$. It implies that $\mathbf{z}^TL_S\mathbf{z}>0$ for any nonzero vertex $\mathbf{z}$. Hence $L_S$ is positive definite and therefore invertible.
\vspace*{3mm}

\noindent
{\bf Claim 1. } If $L_S\mathbf{z}\ge \mathbf{0}$, then $\mathbf{z}\geq \mathbf{0}$.

\vspace*{3mm}

\noindent
{\bf Proof of Claim 1.} Suppose that $L_S\mathbf{z}\ge0$. If $\mathbf{z}$ has a negative
entry, choose $k\in S$ such that $z_k=\mathbf{z}_{min}<0$. Then
\[
0\le(L_S\mathbf{z})_k
=\sum_{j\sim k}(z_k-\widetilde z_j)\le0.
\]
Thus every neighbor of $k$ has the same
negative value. Repeating this argument along a path from $k$ to
$V(G)\setminus S$ contradicts to the fact that $\widetilde z_j=0$ for $j\in V(G)\setminus S$. Therefore $\mathbf{z}\ge0$. This completes the proof this claim.\\

Taking $\mathbf{z}=L_S^{-1}\mathbf{e}_j$ in {\bf Claim 1} for each $j\in S$, we
obtain $(L_S^{-1})_{ij}\ge0$ for all $i,j\in S$.
Fix $i\in S$, and choose a shortest path
$i=i_0,i_1,\ldots,i_r$ from $i$ to $V(G)\setminus S$, where $i_r\in V(G)\setminus S$.
For any $\mathbf{z}\in\RR^S$, the Cauchy--Schwarz inequality gives
\[
z_i^2
=\left[\sum_{a=0}^{r-1}
(\widetilde z_{i_a}-\widetilde z_{i_{a+1}})\right]^2
\le r\sum_{a=0}^{r-1}
(\widetilde z_{i_a}-\widetilde z_{i_{a+1}})^2
\le R\mathbf{z}^TL_S\mathbf{z}.
\]
Set $\mathbf{z}=L_S^{-1}\mathbf{e}_i$. Then $z_i=(L_S^{-1})_{ii}=\mathbf{z}^TL_S\mathbf{z}>0$ as $L^{-1}_S$ is positive definite. Combining this result with the above inequality, we obtain $(L_S^{-1})_{ii}\le R$.
Since $L_S^{-1}$ is symmetric and positive definite, we have 
\[
(L_S^{-1})_{ij}
\le\sqrt{(L_S^{-1})_{ii}(L_S^{-1})_{jj}}\le R.
\]
This completes the proof.
\end{proof}

\begin{lemma}\label{lem:rows}
Let $G$ be connected and $\varnothing\ne S\subsetneq V(G)$. Then
\[
\|L_S^{-1}\mathbf{d}_S\|_\infty\le\min\left\{|S|^3,\frac4{27}|S|^3+5|S|^2\right\}.
\]
\end{lemma}

\begin{proof}
The principal submatrix $L_{G,S}$ of $L(G)$ is block diagonal with respect to the components of
$G[S]$. Let $C$ be the vertex set of one such component ($C=S$ if $G[S]$ is connected).
Let  $\mathbf{d}_0=(d_{G[C]}(i))_{i\in C}$ and $\mathbf{a}=(d_G(i)-d_{G[C]}(i))_{i\in C}$. Then $a_i$ is the number of neighbors of $i$ outside $S$ for every $i\in C$ since there are no edges between $C$ and $S\setminus C$. Note that $\mathbf{d}_C=\mathbf{d}_0+\mathbf{a}$.
Set $\mathbf{h}=L_{G,C}^{-1}\mathbf{d}_C$. By Lemma~\ref{lem:inverse},
every entry of $L_{G,C}^{-1}$ is nonnegative. Thus
\[
\mathbf{h}-\one
=L_{G,C}^{-1}(\mathbf{d}_C-L_{G,C}\one)
=L_{G,C}^{-1}\mathbf{d}_0\ge \mathbf{0}.
\]
Since $G$ is connected and $S$ is proper, there is a vertex $v\in C$
with $a_v\ge1$.
Let $H$ be obtained from $G[C]$ by adding a new vertex
$v_0$ adjacent only to $v$ and  let $\mathbf{d}_{H,C}=(d_H(i))_{i\in C}$. 
Then
\[
L_{H,C}=L_{G,C}-\diag(\mathbf{a}-\mathbf{e}_v),
\qquad \mathbf{d}_{H,C}=\mathbf{d}_0+\mathbf{e}_v.
\]
Since $\mathbf{a}-\mathbf{e}_v\ge\mathbf{0}$ and $\mathbf{h}\ge\one$, we have 
\begin{align*}
L_{H,C}\mathbf{h}=\mathbf{d}_C-\diag(\mathbf{a}-\mathbf{e}_v)\mathbf{h}=\mathbf{d}_{H,C}
  +\diag(\mathbf{a}-\mathbf{e}_v)(\one-\mathbf{h})
\le\mathbf{d}_{H,C}.
\end{align*}
Since $H$ is connected and $C$ is a nonempty proper subset of $V(H)$,
Lemma~\ref{lem:inverse} gives $L_{H,C}^{-1}\ge0$. Hence
\begin{equation}\label{eq:rows-comparison}
\mathbf{h}=L_{H,C}^{-1}L_{H,C}\mathbf{h}
\le L_{H,C}^{-1}\mathbf{d}_{H,C}.
\end{equation}

Fix $u\in C$, and let $u=i_0,i_1,\ldots,i_\ell=v_0$ be a shortest
path in $H$, so $1\le\ell\le|C|$. Set
$\mathbf{z}=L_{H,C}^{-1}\mathbf{e}_u$, and let
$\widetilde{\mathbf{z}}$ be its zero extension to $V(H)$.
Since $\mathbf{z}\ge0$ and $L_{H,C}\mathbf{z}=\mathbf{e}_u$,
then $z_{max}>0$. Now we suppose the vertex $k$ satisfies $z_k=z_{max}$. If 
$z_u<z_{max}$, then
\[
0=(L_{H,C}\mathbf{z})_k
=\sum_{kj\in E(H)}(z_{max}-\widetilde z_j).
\]
Thus every neighbor of $k$ has the same value $z_{max}$. Repeating along a path
in $G[C]$ from $k$ to $u$ gives $z_u=z_{max}$, which  contradicts $z_u<z_{max}$. Otherwise, $z_u=z_{max}$.
By the Cauchy--Schwarz inequality with $\mathbf{z}=L_{H,C}^{-1}\mathbf{e}_u$,
\begin{align*}
z_u^2=\left[\sum_{j=0}^{\ell-1}
  (\widetilde z_{i_j}-\widetilde z_{i_{j+1}})\right]^2\le\ell E_H(\widetilde{\mathbf{z}})
=\ell\mathbf{z}^TL_{H,C}\mathbf{z}
=\ell z_u.
\end{align*}
Hence $0\le z_i\le z_u\le\ell$ for every $i\in C$.
By \eqref{eq:rows-comparison} and the symmetry of $L_{H,C}^{-1}$, we have 
\begin{equation}\label{eq:rows-degree-sum}
\begin{aligned}
h_u\leq\mathbf{e}_u^TL_{H,C}^{-1}\mathbf{d}_{H,C}
=(L_{H,C}^{-1}\mathbf{e}_u)^T\mathbf{d}_{H,C}
=\sum_{j\in C}z_j d_H(j)
\le\ell\sum_{j\in C}d_H(j).
\end{aligned}
\end{equation}
As $\sum_{j\in C}d_H(j)=2|E(G[C])|+1\le|C|^2$,
it follows that $h_u\le\ell|C|^2\le|C|^3$.

For the second bound, the shortest path has $\ell$ vertices in $C$
and has no chord. Every vertex outside the path has at most three
neighbors on it, since two neighbors separated by at least three
path edges would give a shorter path. Thus we have 
\begin{align*}
\sum_{i\in C}d_H(i)
&\le (|C|-\ell)(|C|-\ell-1)+6(|C|-\ell)+2(\ell-1)+1\\
&=(|C|-\ell)^2+5|C|-3\ell-1
\le (|C|-\ell)^2+5|C|.
\end{align*}
Combining this with $\ell\leq |C|$ and \eqref{eq:rows-degree-sum}, we obtain
\[
h_u\le\ell(|C|-\ell)^2+5|C|\ell
\le\frac{4}{27}|C|^3+5|C|^2.
\]
Therefore, for any connected component $G[C]$ of $G[S]$, we conclude that  $$\|L_C^{-1}\mathbf{d}_C\|_\infty\le\min\left\{|C|^3,\frac4{27}|C|^3+5|C|^2\right\}.$$
Since $|C|\le|S|$ and $\|L_S^{-1}\mathbf{d}_S\|_\infty$ is the maximum of $\|L_C^{-1}\mathbf{d}_C\|_\infty$ among all connected components $G[C]$ of $G[S]$,
the desired result follows.
\end{proof}

\begin{lemma}\label{lem:truncation}
Let $G$ be a graph and let $\mathbf{x}=(x_i)^T_{i\in V(G)}\in\RR^n$. For a real number $a$, suppose that
$S=\{i\in V(G):x_i>a\}$ is nonempty and proper. If
$\mathbf{h}=(\mathbf{x}-a\one)_+$, then
\[
L_S\mathbf{h}_S\le(L(G)\mathbf{x})_S.
\]
\end{lemma}
\begin{proof}
For $i\in S$, we have $h_i=x_i-a$, while $h_j=0$ and $x_j\le a$
for $j\notin S$. Thus
\begin{align*}
(L_S\mathbf{h}_S)_i
=\sum_{\substack{j\sim i\\j\in S}}(x_i-x_j)
+\sum_{\substack{j\sim i\\j\notin S}}(x_i-a)\le\sum_{\substack{j\sim i\\j\in S}}(x_i-x_j)
+\sum_{\substack{j\sim i\\j\notin S}}(x_i-x_j)
=(L(G)\mathbf{x})_i,
\end{align*}
which completes the proof.
\end{proof}

\begin{lemma}\label{lem:norm}
Let $G$ be a connected graph, and let $\mathbf{x}$ be a
range-normalized eigenfunction of $G$. Then
$\lambda_2\|\mathbf{x}\|_2^6\ge\frac{729}{21952}$.

\end{lemma}
\begin{proof}
Let $\alpha=x_{\max}-c_{\mathbf{x}}$ and
$\beta=c_{\mathbf{x}}-x_{\min}$. By the definition of $c_{\mathbf{x}}$ and $\mathbf{x}$, we have $\alpha,\beta>0$ and $\alpha+\beta=1$. Take a real number $a$ such that $0<a<x_{\max}$,  
let $S=\{i:x_i>a\}$ and $\mathbf{h}=(\mathbf{x}-a\one)_+$. Then
the set $S$ is nonempty and proper. By Lemmas~\ref{lem:normalization}
and~\ref{lem:truncation}, we have
\[
L_S\mathbf{h}_S
\le (L(G)\mathbf{x})_S
\le \alpha\lambda_2\mathbf{d}_S.
\]
By Lemma~\ref{lem:inverse}, $L_S^{-1}$ is entrywise nonnegative.
Multiplying by $L_S^{-1}$ and applying Lemma~\ref{lem:rows}, we obtain
\[
x_{\max}-a
=\|\mathbf{h}_S\|_\infty
\le\lambda_2\alpha\|L_S^{-1}\mathbf{d}_S\|_\infty
\le\lambda_2\alpha|S|^3.
\]
Take a real number $b$ such that $0<b<-x_{\min}$, let $S'=\{i:x_i<-b\}$. Applying the same
argument to $-\mathbf{x}$, whose $c_{-\mathbf{x}}=-c_{\mathbf{x}}$,
gives $-x_{\min}-b\le\lambda_2\beta|S'|^3$.
Combining the above results with the fact that 
$x_i^2=\int_0^{|x_i|}2t\,dt$, we have
\begin{align*}
\|\mathbf{x}\|_2^2
&=\sum_{x_i>0}\int_0^{x_i}2a\,da
 +\sum_{x_i<0}\int_0^{-x_i}2b\,db\\
&=\int_0^{x_{\max}}2a\,|S|\,da
 +\int_0^{-x_{\min}}2b\,|S'|\,db\\
&\ge\frac{1}{(\lambda_2\alpha)^{1/3}}
 \int_0^{x_{\max}}2a(x_{\max}-a)^{\frac13}\,da+\frac{1}{(\lambda_2\beta)^{1/3}}
 \int_0^{-x_{\min}}2b(-x_{\min}-b)^{\frac13}\,db.
\end{align*}
Note that
\[
\int_0^p2t(p-t)^{\frac13}\,dt
=2\int_0^p(p-s)s^{\frac13}\,ds
=2\left(\frac34-\frac37\right)p^{\frac73}
=\frac9{14}p^{\frac73} ~~\mbox{    for  }~ p>0.
\]
Taking $p=x_{\max}$ and $p=-x_{\min}$ in the respective integrals,
we conclude that
\[
\|\mathbf{x}\|_2^2
\ge\frac9{14}\lambda_2^{-\frac13}
\left(
\frac{x_{\max}^{\frac73}}{\alpha^{\frac13}}
+\frac{(-x_{\min})^{\frac73}}{\beta^{\frac13}}
\right).
\]
By H\"older's inequality with exponents $4/3$ and $4$, and
$\alpha+\beta=1$, we get
\[
\frac{x_{\max}^{\frac73}}{\alpha^{\frac13}}
+\frac{(-x_{\min})^{\frac73}}{\beta^{\frac13}}
\ge \left(x_{\max}^{\frac74}+(-x_{\min})^{\frac74}\right)^{\frac43}.
\]
Since $t^{\frac74}$ is convex on $[0,\infty)$ and
$x_{\max}-x_{\min}=1$, we have
\[
x_{\max}^{\frac74}+(-x_{\min})^{\frac74}
\ge 2\left(\frac{x_{\max}-x_{\min}}{2}\right)^{\frac74}
=2^{-\frac34}.
\]
It follows that $\|\mathbf{x}\|_2^2\ge(9/28)\lambda_2^{-1/3}$,
and hence we get the required result. This completes the proof.
\end{proof}

Now we give a lower bound on $F_n$, which is defined in Section 1.
\begin{theorem}\label{thm:finite}
Let $n\ge4$ and $a=\left(\frac{729}{21952}\right)^{\frac14}$. 
Then
\[
F_n>\frac{a}{(n-2)^{3/4}+a}>0.3569\,n^{-\frac34}.
\]
\end{theorem}

\begin{proof} Let $G$ be a connected graph such that $\overline{G}$ is connected and  $\max\{\lambda_2,\overline{\lambda_2}\}=F_n$. It is clear that $F_n<1$.
By Lemma~\ref{lem:norm}, we have
\[
\|\mathbf{x}\|_2^2\ge\left(\frac{a^4}{F_n}\right)^{\frac13}~~\mbox{and}~~
\|\mathbf{y}\|_2^2\ge\left(\frac{a^4}{F_n}\right)^{\frac13}.
\]
By Lemmas~\ref{lem:coupling} and~\ref{lem:variance}, together with
the facts that $E_G(\mathbf{x})=\lambda_2Q_G(\mathbf{x})$ and $E_{\overline G}(\mathbf{y})=\overline{\lambda}_2Q_{\overline G}(\mathbf{y})$, we have
\begin{align*}
\|\mathbf{x}\|_2^2\|\mathbf{y}\|_2^2
\le E_G(\mathbf{x})+E_{\overline G}(\mathbf{y})\le\frac{F_n(n-2)}{2(1-F_n)}
\left(\|\mathbf{x}\|_2^2+\|\mathbf{y}\|_2^2\right).
\end{align*}
Dividing by $\|\mathbf{x}\|_2^2\|\mathbf{y}\|_2^2$ and using the
two lower bounds above, we obtain
\[
1\le\frac{F_n(n-2)}{2(1-F_n)}
\left(\frac1{\|\mathbf{x}\|_2^2}
+\frac1{\|\mathbf{y}\|_2^2}\right)
\le\frac{(n-2)F_n^{\frac43}}{a^{\frac43}(1-F_n)},~\mbox{ that is,}~~\frac{F_n^4}{(1-F_n)^3}\ge\frac{a^4}{(n-2)^3}.
\]
Since $F_n<1$, we have
\[
F_n\geq \frac{a(1-F_n)^{\frac34}}{(n-2)^{\frac34}}
>\frac{a(1-F_n)}{(n-2)^{\frac34}},
\]
and consequently
\[
F_n>\frac{a}{(n-2)^{3/4}+a}.
\]
By direct comparison, we have $\frac{a}{(n-2)^{\frac34}+a}>0.3569n^{-\frac{3}{4}}$ for $n\geq 4$. This completes the proof.
\end{proof}

\begin{lemma}\label{lem:disconnected}
Let $G$ be a graph of order $n\ge3$ whose complement is disconnected.
Then $\lambda_2\ge\frac{2}{n-1}$, with equality if and only if
$G\cong K_1\vee(2K_s)$, where $n=2s+1$.
\end{lemma}
\begin{proof}
As $\overline G$ is disconnected, we assume that $H_1,\ldots,H_r$ are the connected components of $\overline G$, where
$n_i=|V(H_i)|$ and $n_1\ge\cdots\ge n_r$ with $r\geq 2$. It is clear that $G$ is connected and $n_1\le n-1$. For any nonzero vector
$\mathbf{x}$ with $\one^T\mathbf{x}=0$, we have
\begin{align}
E_{\overline G}(\mathbf{x})
&\le\sum_{i=1}^r\sum_{\substack{u<v\\u,v\in V(H_i)}}(x_u-x_v)^2\nonumber\\
&=\sum_{i=1}^r\left[
 n_i\sum_{v\in V(H_i)}x_v^2
 -\left(\sum_{v\in V(H_i)}x_v\right)^2\right]\nonumber\\
&\le n_1\|\mathbf{x}\|_2^2\le(n-1)\|\mathbf{x}\|_2^2.\label{ss1}
\end{align}
As $\one^T\mathbf{x}=0$, we have 
\begin{align}
E_G(\mathbf{x})+E_{\overline G}(\mathbf{x})=\mathbf{x}^T(L(G)+L(\overline{G}))\mathbf{x}
=n\|\mathbf{x}\|_2^2-\mathbf{x}^TJ\mathbf{x}=n\|\mathbf{x}\|_2^2.\label{ss2}
\end{align}
Thus $E_G(\mathbf{x})\ge\|\mathbf{x}\|_2^2$ by \eqref{ss1}.
Also, $(x_u-x_v)^2\le2(x_u^2+x_v^2)$ implies that
\begin{align}
E_{\overline G}(\mathbf{x})\le
2\sum_{uv\in E(\overline G)}(x_u^2+x_v^2)
=2\mathbf{x}^TD(\overline G)\mathbf{x}.\label{ss3}
\end{align}
By the definition of $Q_G(\mathbf{x})$, we have 
\begin{align*}
Q_G(\mathbf{x})
&\le\mathbf{x}^TD(G)\mathbf{x}\\
&=(n-1)\|\mathbf{x}\|_2^2-\mathbf{x}^TD(\overline G)\mathbf{x}\\
&\le(n-1)\|\mathbf{x}\|_2^2-\frac12E_{\overline G}(\mathbf{x})~~\mbox{by \eqref{ss3}}\\
&=\frac{n-2}{2}\|\mathbf{x}\|_2^2+\frac12E_G(\mathbf{x})~~\mbox{by \eqref{ss2}}\\
&\le\frac{n-1}{2}E_G(\mathbf{x}) ~~\mbox{as $E_G(\mathbf{x})\ge\|\mathbf{x}\|_2^2$}.
\end{align*}
Every nonconstant vector can be translated to have ordinary mean
zero without changing $E_G$ or $Q_G$. Hence Lemma~\ref{lem:variational}
gives $\lambda_2(G)\ge \frac{2}{n-1}$. The first part of the proof is completed. 

Suppose that $\lambda_2(G)=\frac{2}{n-1}$. Then all the inequalities in \eqref{ss1} and \eqref{ss3} hold with equality. In particular,
\[
E_{\overline G}(\mathbf{x})=(n-1)\|\mathbf{x}\|_2^2,
\qquad
E_{\overline G}(\mathbf{x})=2\mathbf{x}^TD(\overline G)\mathbf{x}.
\]
The first equality, together with $\mathbf{x}\ne0$, forces $n_1=n-1$ and $x_v=0$ for $v\in V(H_2)$.
Thus $\overline{G}\cong H_1\bigcup K_1$. By the second the equality, we have $x_u=-x_v$ if $uv\in E(\overline{G})$, that is, $x_u=-x_v$ if $uv\in E(H_1)$. As $\mathbf{x}\ne0$ and $H_1$ is connected, then $H_1$ is bipartite and $|x_u|=x_{max}$ for every $u\in V(H_1)$. Combining these results, we have 
$$E_{\overline G}(\mathbf{x})=2\vol(H_1)x^2_{max}~~~~\mbox{and}~~~~ \|\mathbf{x}\|_2^2=(n-1)x^2_{max}.$$
As $E_{\overline G}(\mathbf{x})=(n-1)\|\mathbf{x}\|_2^2$, we obtain that $\vol(H_1)=\frac{(n-1)^2}{2}$. Since $H_1$ is a connected bipartite graph with order $n-1$, then $H_1\cong K_{(n-1)/2,\,(n-1)/2}$, that is, $G\cong K_1\vee(2K_{\frac{n-1}{2}})$.
Conversely, let $G\cong K_1\vee(2K_{\frac{n-1}{2}})$. Then $\lambda_2(G)=2/(n-1)$ by Lemma \ref{lms1}. This completes the proof.
\end{proof}

 Now we give the proof of Theorem~\ref{thm:main}.
\begin{proof}[Proof of Theorem~\ref{thm:main}]
If $G$ or $\overline G$ is disconnected, the result, including the
equality cases, follows from Lemma~\ref{lem:disconnected}.
Otherwise, both $G$ and $\overline G$ are connected. By
Theorem~\ref{thm:finite}, it suffices to prove that for $n\geq 488$, 
\[
\frac{a}{(n-2)^{3/4}+a}>\frac2{n-1},
\qquad a=\left(\frac{729}{21952}\right)^{\frac14}.
\]
This is equivalent to
\[
\frac{(n-3)^4}{(n-2)^3}>\frac{351232}{729}.
\]
As $n\geq 488$, the above inequality holds. This completes the proof of the theorem.
\end{proof}

\section{Proofs of Theorems~\ref{thm:explicit} and~\ref{thm:asymptotic}}\label{sec:product}

\begin{lemma}\label{lem:shortdiam}
Let $G$ be a connected graph with $\diam(G)\le3$, and let
$\mathbf{x}$ be a range-normalized eigenfunction of $G$.
If $\lambda_2\le\frac18$, then
$\lambda_2\|\mathbf{x}\|_2^4>\frac1{12288}$.

\end{lemma}
\begin{proof}
Replacing $\mathbf{x}$ by $-\mathbf{x}$ if necessary, we assume that
$x_{\max}\ge1/2$. Let $S=\{i\in V(G):x_i>\frac{x_{\max}}{2}\}$.
It is clear that $\frac{x_{\max}^2}{4}|S|
\le\sum_{i\in S}x_i^2\le\|\mathbf{x}\|_2^2$, which follows that  
\begin{align}
   |S|\le\frac{4\|\mathbf{x}\|_2^2}{x_{\max}^2}
\le16\|\mathbf{x}\|_2^2.\label{sun1} 
\end{align}
Since $x_{min}<c_{\mathbf{x}}<x_{max}$ and $x_{max}-x_{min}=1$, then $|x_i-c_{\mathbf{x}}|<1$ for every $i\in S$. Then by Lemma~\ref{lem:normalization} and the condition that  $\lambda_2\le1/8$, for $i\in S$, we have 
\[
\frac1{d_G(i)}\sum_{j\sim i}x_j
=x_i-\lambda_2(x_i-c_{\mathbf{x}})
>\frac{x_{\max}}2-\lambda_2\ge\frac18.
\]
By the Cauchy--Schwarz inequality,
\begin{align}
\frac{d_G(i)^2}{64}
<\left(\sum_{j\sim i}x_j\right)^2
\le d_G(i)\sum_{j\sim i}x_j^2
\le d_G(i)\|\mathbf{x}\|_2^2, \mbox{ that is, } d_G(i)<64\|\mathbf{x}\|_2^2.\label{sun2}
\end{align}
Set $\mathbf{h}=(\mathbf{x}-(x_{\max}/2)\one)_+$.
By Lemmas~\ref{lem:normalization} and~\ref{lem:truncation},
\[
L_S\mathbf{h}_S\le(L(G)\mathbf{x})_S
\le\lambda_2\mathbf{d}_S.
\]
Since $\diam(G)\le3$, Lemma~\ref{lem:inverse} gives
$0\le(L_S^{-1})_{ij}\le3$ for $i,j\in S$.
Combining the above results, we obtain that 
\begin{align*}
\frac14\le\frac{x_{\max}}2
&=\|\mathbf{h}_S\|_\infty
\le\lambda_2\|L_S^{-1}\mathbf{d}_S\|_\infty\\
&<64\lambda_2\|\mathbf{x}\|_2^2
\max_{i\in S}\sum_{j\in S}(L_S^{-1})_{ij}~~ \mbox{ by \eqref{sun2}}\\
&\le192\lambda_2|S|\|\mathbf{x}\|_2^2\\
&\le3072\lambda_2\|\mathbf{x}\|_2^4~~\mbox{ by \eqref{sun1}}.
\end{align*}
It follows that $\lambda_2\|\mathbf{x}\|_2^4>\frac{1}{12288}$.
This completes the proof.
\end{proof}

\begin{lemma}\label{lem:explicit-product}
Let $G$ and $\overline G$ be connected graphs of order $n\ge10^{48}$
with $\diam(\overline G)\le3$.
If $\max\{\lambda_2,\overline{\lambda_2}\}\le5n^{-\frac34}$, then
\[
n^3\lambda_2\overline{\lambda_2}^{\,3}>\frac{54}{(1+58n^{-1/24})^4}.
\]
\end{lemma}

\begin{proof}
Let $\mathbf{x},\mathbf{y}$ be range-normalized eigenfunctions of
$G,\overline G$, respectively. Replacing $\mathbf{x}$ by
$-\mathbf{x}$ if necessary, we assume that $x_{\max}\ge\frac12$.
Denoted by 
\[
C=\frac{\lambda_2(n-2)}{2(1-\lambda_2)},\qquad
\overline{C}=
\frac{\overline{\lambda_2}(n-2)}{2(1-\overline{\lambda_2})}.
\]
Let  $z=n^{-\frac{1}{24}}$. Then $0<z\le \frac{1}{100}$ and
$\lambda_2,\overline{\lambda_2}<\frac{1}{8}$ as $n\ge10^{48}$.
By Lemma~\ref{lem:variance} and the definitions of $\mathbf{x}$ and
$\mathbf{y}$, we obtain $E_G(\mathbf{x})=\lambda_2Q_G(\mathbf{x}) \le C\|\mathbf{x}\|_2^2$ and 
$E_{\overline G}(\mathbf{y}) =\overline{\lambda_2}Q_{\overline G}(\mathbf{y})\le\overline{C}\|\mathbf{y}\|_2^2$.
Applying Lemma~\ref{lem:shortdiam} to $\overline G$ gives
$\|\mathbf{y}\|_2^2\ge(12288\overline{\lambda_2})^{-1/2}$.
Combining this with $C\le\lambda_2n$, we have
\begin{equation}\label{eq:product-ratio}
\frac{C}{\|\mathbf{y}\|_2^2}
\le\sqrt{12288}\,n\lambda_2\sqrt{\overline{\lambda_2}}
\le\sqrt{12288}\,5^{\frac32}n^{-\frac18}
<1240z^3<\frac14.
\end{equation}
By Lemma~\ref{lem:coupling},
\[
\|\mathbf{x}\|_2^2\|\mathbf{y}\|_2^2
\le E_G(\mathbf{x})+E_{\overline G}(\mathbf{y})
\le C\|\mathbf{x}\|_2^2+\overline{C}\|\mathbf{y}\|_2^2.
\]
By the above result with \eqref{eq:product-ratio} and
$\overline{C}<\frac{2n\overline{\lambda_2}}{3}$ (obtained by its definition), we have
\begin{equation}\label{eq:product-norm}
\|\mathbf{x}\|_2^2
\le\frac{\overline{C}}{1-C/\|\mathbf{y}\|_2^2}
\le\frac43\overline{C}< n\overline{\lambda_2}\le5n^{\frac14}.
\end{equation}
By Lemma~\ref{lem:normalization} and $|x_i-c_{\mathbf{x}}|\le1$, for every $i\in V(G)$, we have
\[
|x_i|=\left|\lambda_2(x_i-c_{\mathbf{x}})+\frac{1}{d_G(i)}\sum_{j\sim i}x_j\right|\le\lambda_2+\left|\frac{1}{d_G(i)}\sum_{j\sim i}x_j\right|
\le\lambda_2+\frac{\|\mathbf{x}\|_2}{\sqrt{d_G(i)}}.
\]
Set $t_i=(|x_i|-\lambda_2)_+$. Then the above result implies that $d_G(i)t_i^2\le\|\mathbf{x}\|_2^2$, which gives
$\sum_i d_G(i)t_i^4\le\|\mathbf{x}\|_2^2\sum_i x_i^2=\|\mathbf{x}\|_2^4$.
Applying H\"older's inequality with this result, we get 
\[
\sum_i d_G(i)t_i
=\sum_i \bigl(d_G(i)t_i^4\bigr)^{\frac14}d_G(i)^{\frac34}
\le
\left(\sum_i d_G(i)t_i^4\right)^{\frac14}
\left(\sum_i d_G(i)\right)^{\frac34}\leq \vol(G)^{\frac34}\|\mathbf{x}\|_2.
\]
By the definition of $c_{\mathbf{x}}$ with the above result and $|x_i|\le\lambda_2+t_i$, we have 
\[
|c_{\mathbf{x}}|
\le\frac{\sum_i d_G(i)|x_i|}{\vol(G)}
\le\lambda_2+\frac{\sum_i d_G(i)t_i}{\vol(G)}\leq \lambda_2+\vol(G)^{-\frac{1}{4}}\|\mathbf{x}\|_2.
\]
As $G$ is connected, $\vol(G)> n$. By
\eqref{eq:product-norm} and $\lambda_2\le5n^{-\frac34}$, we have
\begin{equation}
|c_{\mathbf{x}}|
\le 5n^{-\frac34}+\sqrt{5}\,n^{-\frac18}
=5z^{18}+\sqrt{5}\,z^3< z.\label{sun41}
\end{equation}
Let $S=\{i:x_i>10z\}$. It is clear that the set $S$ is nonempty and proper. Set
\[
g_i=\min\left\{1,\frac{(x_i-5z)_+}{5z}\right\}~~\mbox{and}~~
\mathbf{w}=\mathbf{g}-\frac{\one^T\mathbf{g}}{n}\one.
\]
Note that $g_{\max}=1$ and $g_{\min}=0$. Then
$\one^T\mathbf{w}=0$ and $w_{\max}-w_{\min}=1$.
Since $g_i=1$ for $i\in S$ and $g_i\le \frac{x_i^2}{(25z^2)}$ for every $i$,
we have
\[
\|\mathbf{w}\|_2^2
=\sum_i g_i^2-\frac{(\sum_i g_i)^2}{n}
\ge |S|-\frac{\|\mathbf{x}\|_2^4}{625nz^4}.
\]
As $|g_i-g_j|\le \frac{|x_i-x_j|}{5z}$ and $E_G(\mathbf{x})\le C\|\mathbf{x}\|_2^2$ obtained before, then
$$E_G(\mathbf{w})=E_G(\mathbf{g})\leq \frac{E_G(\mathbf{x})}{25z^2}\le \frac{C\|\mathbf{x}\|_2^2}{25z^2}.$$
Applying Lemma~\ref{lem:coupling} to $\mathbf{w}$ and $\mathbf{y}$ with the above two results and $E_{\overline G}(\mathbf{y})\le\overline{C}\|\mathbf{y}\|_2^2$, we have 
\begin{align*}
\left(|S|-\frac{\|\mathbf{x}\|_2^4}{625nz^4}\right)\|\mathbf{y}\|_2^2\le \|\mathbf{w}\|_2^2\|\mathbf{y}\|_2^2\le E_G(\mathbf{w})+E_{\overline G}(\mathbf{y})\le \frac{C\|\mathbf{x}\|_2^2}{25z^2}+\overline{C}\|\mathbf{y}\|_2^2.
\end{align*}
Then 
\begin{align}
|S| &\le \overline{C}+\frac{1}{25z^2}\frac{C}{\|\mathbf{y}\|_2^2}\|\mathbf{x}\|_2^2
+\frac{\|\mathbf{x}\|_2^4}{625nz^4}\nonumber\\
&\le\overline{C}\left( 1+\frac{1240z^3}{25z^2}\frac{4}{3}
+\frac{16\overline{C}}{5625nz^4}\right)~~\mbox{by \eqref{eq:product-ratio} and \eqref{eq:product-norm}}\nonumber\\
&\le \overline{C}(1+66.2z+0.015z^{14}), ~~\mbox{as $\overline{C}<n\overline{\lambda_2}$ and $\overline{\lambda_2}\leq 5z^{18}$}\nonumber\\
&< \overline{C}(1+66.3z).\nonumber
\end{align}
Since $\overline{\lambda_2}\le5z^{18}< \frac{z}{10+z}$,
we have 
$$ \overline{C}=\frac{\overline{\lambda_2}(n-2)}{2(1-\overline{\lambda_2})}<\frac{n\overline{\lambda_2}}{2}(1+\frac{z}{10}).$$
Combining the above two results with $0<z\le \frac{1}{100}$, it follows that
\begin{equation}\label{eq:explicit-level}
|S|\le\frac{n\overline{\lambda_2}}{2}(1+66.3z)(1+\frac{z}{10})<\frac{n\overline{\lambda_2}}{2}(1+67z).
\end{equation}
Let $\mathbf{h}=(\mathbf{x}-10z\one)_+$. Lemmas~\ref{lem:normalization} and~\ref{lem:truncation} give 
 $L_{S}\mathbf{h}_{S}\le\lambda_2(x_{\max}-c_{\mathbf{x}})\mathbf{d}_{S}$.
As $L_{S}^{-1}$ is entrywise nonnegative by Lemma~\ref{lem:inverse}, applying Lemma~\ref{lem:rows} with the above result, we have 
$$x_{\max}-10z=\|\mathbf{h}_{S}\|_\infty\leq \lambda_2(x_{\max}-c_{\mathbf{x}})\|L_S^{-1}\mathbf{d}_{S}\|_\infty\leq \lambda_2(x_{\max}-c_{\mathbf{x}})\min\left\{|S|^3,\frac4{27}|S|^3+5|S|^2\right\}.$$
By  $x_{\max}\ge\frac12$ and \eqref{sun41}, we get 
\[
\frac{x_{\max}-10z}{x_{\max}-c_{\mathbf{x}}}
\ge\frac{x_{\max}-10z}{x_{\max}+z}\ge1-22z.
\]
Combining these two results, we obtain
\begin{equation}\label{eq:product-ground}
\min\left\{|S|^3,\frac4{27}|S|^3+5|S|^2\right\}\geq \frac{1-22z}{\lambda_2}.
\end{equation}
The first bound in \eqref{eq:product-ground} gives
$|S|\geq 10^{-\frac13}z^{-6}>3^{-1}z^{-6}$ as $1-22z>0.5$ and $\lambda_2\leq 5z^{18}$.
Using the second bound, we have
\[
\lambda_2|S|^3
\ge\frac{1-22z}{4/27+5/|S|}
\ge\frac{27}{4}\frac{1-22z}{1+102z^6}.
\]
Combining this result with \eqref{eq:explicit-level} gives
\[
n^3\lambda_2\overline{\lambda_2}^{\,3}
\ge\frac{8\lambda_2|S|^3}{(1+67z)^3}
\ge\frac{54(1-22z)}{(1+67z)^3(1+102z^6)}.
\]
As $z\leq \frac{1}{100}$, we have $\frac{1+102z^6}{1-22z}<1+30z$. Thus we get 
\[
\left(\frac{(1+67z)^3(1+102z^6)}{1-22z}\right)^{\frac14}<\left((1+67z)^3(1+30z)\right)^{\frac14}
\le\frac{3(1+67z)+(1+30z)}4<1+58z,
\]
which implies the required result. This completes the proof.
\end{proof}

Now we are ready to give the proof of Theorem~\ref{thm:explicit}.
\begin{proof}[Proof of Theorem~\ref{thm:explicit}]
Let $G$ and $\overline G$ be connected graphs of order $n\ge10^{48}$.
Without loss of generality, we assume that $\diam(G)\geq \diam(\overline G)$. Due to a well-known result that  $\min\{\diam(G),\diam(\overline G)\}\le3$, then $\diam(\overline G)\le3$. If $\max\{\lambda_2,\overline{\lambda_2}\}\ge5n^{-\frac34}$, 
then the required bounds for $F_n$ and $S_n$ follows directly as  $54^{\frac14}<2.72$, $2^{\frac94}<5$ and $n\geq 10^{48}$.
Otherwise, $\max\{\lambda_2,\overline{\lambda_2}\}<5n^{-\frac34}$. By Lemma \ref{lem:explicit-product}, we have 
\[
\left(\max\{\lambda_2,\overline{\lambda_2}\}\right)^{\,4}
\ge\lambda_2\overline{\lambda_2}^{\,3}
\ge\frac{54n^{-3}}{(1+58n^{-1/24})^4}~~\mbox{and}
\]
\begin{align*}
\lambda_2+\overline{\lambda_2}=\lambda_2+\frac{\overline{\lambda_2}}3
+\frac{\overline{\lambda_2}}3+\frac{\overline{\lambda_2}}3\ge4\left(\frac{\lambda_2\overline{\lambda_2}^{\,3}}{27}\right)^{\frac14}
\ge\frac{2^{9/4}n^{-3/4}}{1+58n^{-1/24}}.
\end{align*}
which gives the required bounds on $F_n$ and $S_n$ again. This completes the proof of the theorem. 
\end{proof}

\begin{remark}
The constants $58$ and $10^{48}$ in Theorem~\ref{thm:explicit} are
not optimized. The constructions below show that the leading terms
of both bounds are optimal.
\end{remark}

For integers $k,b\ge2$ and $\ell\ge1$, let $H(k,\ell,b)$ be the
graph obtained from disjoint copies of $K_k$ and $K_{b,b}$ by joining
$v_{\ell+1}\in V(K_k)$ and $v_{\ell+k+1}\in V(K_{b,b})$ with the path
\[
v_{\ell+1},v_1,\ldots,v_\ell,v_{\ell+k+1},
\]
where $V(K_k)=\{v_{\ell+1},\ldots,v_{\ell+k}\}$ and $V(K_{b,b})=\{v_{\ell+k+1},\ldots,v_{\ell+k+2b}\}$. Then $H(k,\ell,b)$ has order $n=k+\ell+2b$. 

\begin{lemma}\label{lem:construction}
Let $H\cong H(k,\ell,b)$ defined above. Then 
\[
\lambda_2(H)\le\frac{2b^2+k^2-k+2}{(\ell+1)(k^2-k+1)(2b^2+1)},\qquad
\lambda_2(\overline H)\le
\frac{2b(k+\ell)-1}{2b(k+\ell+b-1)-1-1/\vol(\overline H)}.
\]
\end{lemma}
\begin{proof} First, we prove the upper bound of $\lambda_2(H)$.
Define a vector $\mathbf{f}\in \RR^{k+\ell+2b}$ such that $f_i=1$ for $v_i\in V(K_k)$, $f_i=0$ for $v_i\in V(K_{b,b})$, and  $f_i=1-\frac{i}{\ell+1}$ at $v_i\in V(H)\setminus(V(K_k)\bigcup V(K_{b,b}))$. Thus
\[
E_H(\mathbf{f})=(\ell+1)\left(\frac1{\ell+1}\right)^2
=\frac1{\ell+1}.
\]
By the definition of $Q_H(\mathbf{f})$ and the values of $\mathbf{f}$
on $K_k$ and $K_{b,b}$,
\begin{align*}
Q_H(\mathbf{f})
&\ge \sum\limits_{i=\ell+1}^{k+\ell+2b} d_H(v_i)(f_i-c_{\mathbf{f}})^2\\
&= (k^2-k+1)(1-c_{\mathbf{f}})^2+(2b^2+1)c_{\mathbf{f}}^2\\
&=(2b^2+k^2-k+2)\left(c_{\mathbf{f}}-\frac{k^2-k+1}{2b^2+k^2-k+2}\right)^2
+\frac{(k^2-k+1)(2b^2+1)}{2b^2+k^2-k+2}.\\
&\ge\frac{(k^2-k+1)(2b^2+1)}{2b^2+k^2-k+2}.
\end{align*}
Applying Lemma~\ref{lem:variational} to $\mathbf{f}$ gives the
bound for $\lambda_2(H)$.

 Next we prove the upper bound of $\lambda_2(\overline{H})$. Without loss of generality, we assume that $\{v_{\ell+k+1},\,\ldots,v_{\ell+k+b}\}$ and $\{v_{\ell+k+b+1},\,\ldots,v_{\ell+k+2b}\}$ are the two partitions of $K_{b,b}$.
Define a vector $\mathbf{g}\in\RR^{k+\ell+2b}$ such that $g_i=0$ for $1\leq i\leq \ell+k$, $g_i=1$ for $\ell+k+1\leq i\leq \ell+k+b$, and  $g_i=-1$  for $i\geq \ell+k+b+1$. Thus
$E_{\overline H}(\mathbf{g})=2b(k+\ell)-1$ and $c_{\mathbf{g}}=\frac{-1}{\vol(\overline{H})}$. Moreover, we have 
$$
Q_{\overline{H}}(\mathbf{g})
=\sum\limits_{i=1}^{k+\ell+2b}d_{\overline{H}}(v_i)g^2_i-\vol(\overline{H})c_{\mathbf{g}}^2=2b(k+\ell+b-1)-1-\frac{1}{\vol(\overline{H})}.$$
Hence, Lemma~\ref{lem:variational} gives the bound for $\lambda_2(\overline H)$.
This completes the proof.
\end{proof}

Now we prove Theorem~\ref{thm:asymptotic}.
\begin{proof}[Proof of Theorem~\ref{thm:asymptotic}]
Let $H=H\left(2\ell,\ell,\frac{n-3\ell}{2}\right)$, where  $\ell$ is a nearest positive integer to
$(\frac{n}{24})^{\frac14}$ and $\ell\equiv n\pmod2$.
For all sufficiently large $n$, the graph $H$ has order $n$, and
both $H$ and $\overline H$ are connected. Moreover, we have 
$\ell=(\frac{n}{24})^{\frac14}+O(1)$,  $4\ell^2-2\ell+1\sim4\ell^2$ and $\frac{(n-3\ell)^2}{2}+1\sim\frac{n^2}{2}$.
By Lemma~\ref{lem:construction} with the above facts, we get 
\begin{align*}
\lambda_2(H)
&\le\frac{1+(4\ell^2-2\ell+1)(\frac{(n-3\ell)^2}{2}+1)^{-1}}{(\ell+1)(4\ell^2-2\ell+1)}
=\frac{1+o(1)}{4\ell^3}
=(54^{\frac14}+o(1))n^{-\frac34}~~\mbox{and }\\
\lambda_2(\overline H)
&\le \frac{3\ell(n-3\ell)-1}{(n-3\ell)((n+3\ell)/2-1)-1-1/\vol(\overline H)}=(1+o(1))\frac{6\ell}{n}
=(54^{\frac14}+o(1))n^{-\frac34}.
\end{align*}
By the definition of $F_n$ and Theorem~\ref{thm:explicit}, we obtain
\[
\frac{54^{1/4}}{1+58n^{-1/24}}
\le n^{\frac34}F_n
\le n^{\frac34}\max\{\lambda_2(H),\lambda_2(\overline H)\}
\le54^{\frac14}+o(1).
\]

Next, let $H^{\prime}=H\left(2p,p,\frac{n-3p}{2}\right)$, where  $p$ is a nearest positive integer to
$(\frac{n}{8})^{\frac14}$ and $p\equiv n\pmod2$.
Then $p=(\frac n8)^{\frac14}+O(1)$. Applying
Lemma~\ref{lem:construction} again, we have
\begin{align*}
\lambda_2(H^{\prime})
&\le\frac{1+o(1)}{4p^3}
=(2^{\frac14}+o(1))n^{-\frac34},\\
\lambda_2(\overline{H^{\prime}})
&\le(1+o(1))\frac{6p}{n}
=(3\cdot2^{\frac14}+o(1))n^{-\frac34}.
\end{align*}
By the definition of $S_n$ and Theorem~\ref{thm:explicit},
\[
\frac{2^{9/4}}{1+58n^{-1/24}}
\le n^{\frac34}S_n
\le n^{\frac34}\bigl(\lambda_2(H^{\prime})+\lambda_2(\overline{H^{\prime}})\bigr)
\le2^{\frac94}+o(1).
\]
This completes the proof of the theorem.
\end{proof}

\begin{remark}
For positive $\lambda_2$ and $\overline{\lambda_2}$, equality in
$\max\{\lambda_2,\overline{\lambda_2}\}^4
\ge\lambda_2\overline{\lambda_2}^{\,3}$ holds if and only if
$\lambda_2=\overline{\lambda_2}$. Equality in
\[
\lambda_2+\overline{\lambda_2}
\ge4\left(\frac{\lambda_2\overline{\lambda_2}^{\,3}}{27}\right)^{1/4}
\]
holds if and only if $\overline{\lambda_2}=3\lambda_2$.
The choices of $\ell$ and $p$ give these respective ratios in the construction
bounds. Although $F_n\le S_n\le2F_n$, these comparisons alone do not
determine either optimal leading constant from the other.
\end{remark}

\section{Concluding remarks}\label{sec:concluding}

In this paper, we studied Nordhaus--Gaddum--type problems for the normalized algebraic connectivity $\lambda_2(G)$. We first determined the minimum of $\max\{\lambda_2(G),\lambda_2(\overline{G})\}$, together with extremal graps among all $n$-vertex graphs for $n\ge488$. This improves the result in \cite{KM} and confirms Conjecture~\ref{conj:max} for $n\ge488$, including a characterization of all extremal graphs. As a direct consequence, the same lower bound holds for $\lambda_2(G)+\lambda_2(\overline{G})$, with the same equality cases.

When both $G$ and $\overline{G}$ are both connected,  the stronger lower bounds on 
$\max\{\lambda_2(G),\lambda_2(\overline{G})\}$ and  $\lambda_2(G)+\lambda_2(\overline{G})$ were obtained.
 Moreover, we showed that these leading terms are optimal by constructing a class of graphs.
This answers the question of Kim and Madras \cite{KM} concerning the optimal exponent and determines the sharp leading constants for both quantities. However, the sharp lower bounds on $F_n$ and $S_n$ are still unknown. Hence we propose the following problems.
\begin{problem}\label{prob:finite}
 Determine sharp lower bounds on $F_n$ and $S_n$ in terms of $n$, respectively. 
\end{problem}

\begin{problem}\label{prob:extremal}
Characterize the graphs attaining $F_n$ and $S_n$, at least for sufficiently large $n$. In particular, are the constructions used to prove the optimality of the leading terms the only extremal graphs up to isomorphism?
\end{problem}

 Since there are only few  Nordhaus--Gaddum--type results on normalized Laplacian eigenvalues. It is also mainfull to extend the results of this paper to other normalized Laplacian eigenvalues.

 \vspace*{3mm}
 
 \noindent
 {\bf Acknowledgement.} K. C. Das is supported by National Research Foundation funded by the Korean government (Grant No. RS-2026-25475577). We hereby acknowledge that GPT--6.1 Pro  and DeepSeek V4.1 were used solely for language checking and improvement. The authors reviewed and revised the AI-assisted material and take full responsibility for the manuscript.

 \vspace*{3mm}

\noindent
\textbf{Declaration of competing interest.}
 The authors declare that they have no competing financial interests or personal relationships that could have influenced this work.

 \vspace*{3mm}
 
\noindent
{\bf Data availability.} Not Applicable.


\begin{thebibliography}{9}



\bibitem{AH}
M.~Aouchiche, P.~Hansen,
A survey of Nordhaus--Gaddum type relations,
\emph{Discrete Applied Mathematics}
\textbf{161} (2013) 466--546.


\bibitem{CAV}
M. Cavers, 
\emph{The normalized Laplacian matrix and general Randi\'c index of graphs},
PhD dissertation, University of Regina, 2010.

\bibitem{Chung}
F.~R.~K.~Chung,
\emph{Spectral Graph Theory},
CBMS Regional Conference Series in Mathematics, Vol.~92,
American Mathematical Society, Providence, RI, 1997.

\bibitem{EK}
M.~Einollahzadeh, M.~M.~Karkhaneei,
On the lower bound of the sum of the algebraic
connectivity of a graph and its complement,
\emph{Journal of Combinatorial Theory, Series B}
\textbf{151} (2021) 235--249.


\bibitem{FKK}
J.~N.~Faught, M.~Kempton, A.~Knudson,
A Nordhaus--Gaddum type problem for the normalized Laplacian spectrum
and graph Cheeger constant,
\emph{Applied Mathematics and Computation} \textbf{480} (2024) 128920.




\bibitem{KM}
S.~Kim, N.~Madras,
A Nordhaus--Gaddum problem for the spectral gap of a graph,
\emph{Journal of Graph Theory} \textbf{110} (2025) 132--144.

\bibitem{LSD}
P. Liu, S. Sun, K. C. Das,
A sharp Nordhaus–Gaddum–type lower bound for the
normalized algebraic connectivity of a graph, arXiv:2612.32121.



\bibitem{NG}
E.~A.~Nordhaus, J.~W.~Gaddum,
On complementary graphs,
\emph{American Mathematical Monthly}
\textbf{63} (1956) 175--177.


\bibitem{YL} Z. You, B. Liu, The Laplacian spread of graphs, \emph{Czechoslov. Math. J.} \textbf{62} (1) (2012) 155--168.

\bibitem{ZSH} M. Zhai, J. Shu, Y. Hong, On the Laplacian spread of graphs, \emph{Appl. Math. Lett.} \textbf{24} (12) (2011) 2097--2101.

\end{thebibliography}
\end{document}